\documentclass[11pt,a4paper,reqno]{amsart}
\usepackage[T1]{fontenc}
\usepackage{lmodern,amssymb}
\usepackage[expansion=false]{microtype}
\usepackage[hmargin=24mm,vmargin=24mm,headheight=14pt,headsep=8mm,footskip=12mm]{geometry}

\usepackage[hidelinks,bookmarksnumbered]{hyperref}
\hypersetup{pdftitle={A curvature proof of Vojta's geometric height inequality},
	pdfauthor={Kefeng Liu,Liangdi Zhang,and Shiming Zhang},
	pdfsubject={Geometric heights over complex function fields}}
\theoremstyle{plain}
\newtheorem{theorem}{Theorem}[section]
\newtheorem{proposition}[theorem]{Proposition}
\newtheorem{lemma}[theorem]{Lemma}
\newtheorem{corollary}[theorem]{Corollary}
\theoremstyle{definition}
\newtheorem{example}[theorem]{Example}
\numberwithin{equation}{section}
\newcommand{\eps}{\varepsilon}
\newcommand{\ii}{\sqrt{-1}}
\newcommand{\Bcirc}{B^\circ}
\newcommand{\Krel}{\omega_{X/B}}
\newcommand{\supp}{\operatorname{Supp}}
\newcommand{\red}{\mathrm{red}}
\newcommand{\verti}{\mathrm{vert}}
\newcommand{\ord}{\operatorname{ord}}
\newcommand{\length}{\operatorname{length}}
\newcommand{\Ram}{\operatorname{Ram}}
\newcommand{\pr}{\operatorname{pr}}
\newcommand{\OO}{\mathcal O}
\newcommand{\PP}{\mathbb P}
\newcommand{\QQ}{\mathbb Q}
\newcommand{\norm}[1]{\lVert#1\rVert}
\newcommand{\Real}{\operatorname{Re}}
\newcommand{\eerr}{\frac{(1+\eps)^2}{\eps}}
\title[A curvature proof of Vojta's geometric height inequality]{A curvature proof of Vojta's\\ geometric height inequality}
\author{Kefeng Liu}
\address{Mathematical Sciences Research Center, Chongqing University of Technology, Chongqing 400054, China}
\email{kefengliu@cqut.edu.cn}
\author{Liangdi Zhang}
\address{Mathematical Sciences Research Center, Chongqing University of Technology, Chongqing 400054, China}
\email{ldzhang91@163.com}
\author{Shiming Zhang}
\address{School of Mathematical Sciences, Chongqing Normal University, Chongqing 401331, China}
\email{1257136979@qq.com}
\date{}

\begin{document}
	
	\begin{abstract}
		We give a curvature proof of Vojta's logarithmic $1+\eps$ height
		inequality for curves over complex function fields, with no bound on
		the degree of the point.
		For $0<\eps\le1$ the additive constant in the normalized
		inequality is $O(\eps^{-1})$. If $q$ denotes the sum of the
		discriminant and the truncated counting function, corrected for
		the zeros of the differential, this gives
		$h\le q+O(\sqrt{1+\max\{q,0\}})$.
		The correction is intrinsic to the horizontal curve on the given
		model. The estimates hold on normal projective models and are
		uniform in the weights of a fixed collection of divisors on a smooth model.
	\end{abstract}
	\maketitle
	
	\section{Introduction}\label{sec:intro}
	
	Vojta's height inequality bounds the canonical height of an algebraic
	point in terms of the discriminant of its field of definition.
	For a smooth projective geometrically connected curve $F$ of genus
	at least two over a number field $K$, Vojta
	\cite[(5.5.0.1)]{VBook}, \cite[Conjecture~0.1]{Vojta} proposed the bound
	\begin{equation}\label{eq:number}
		h_{K_F}(P)\le(1+\eps)
		\frac{\log|\operatorname{Disc}(K(P))|}{[K(P):\QQ]}+O_{F,K,r,\eps}(1)
	\end{equation}
	for each $r\ge1$ and $\eps>0$, uniformly for $[K(P):K]\le r$.
	Here $P\in F(\overline K)$ and $h_{K_F}$ is an absolute logarithmic
	height attached to a canonical divisor.
	His logarithmic formulation \cite[Conjecture~2.3]{Vabc} counts each
	prime of contact once. A proof for points of bounded degree is
	proposed in \cite{OAI}.
	
	Over a complex function field, a point corresponds to a horizontal
	curve on a fibred surface, and its discriminant is measured by the
	ramification of its map to the base. Early bounds for sections are
	due to Parshin \cite{Parshin}, Szpiro \cite{Szpiro} and
	Esnault--Viehweg \cite[Theorem~1 and p.~70]{EV}.
	Vojta \cite[Theorem~0.2]{Vojta} proved the canonical inequality with
	coefficient $2+\eps$ for points of arbitrary degree. Moriwaki
	\cite{Moriwaki} and Tan \cite[Introduction and Theorem~A]{Tan}
	obtained bounds with a coefficient linear in the fibre genus.
	For semistable nonisotrivial fibrations of genus at least two,
	Liu \cite[Theorem~0.2]{Liu} obtained a canonical height bound involving
	the degree of the point and the number of ramification points on the cover.
	
	McQuillan's proof uses the lift to the projectivized logarithmic
	cotangent bundle \cite[Theorem~3.1 and \S6]{Gasbarri}.
	Yamanoi \cite[Theorem~5]{Yamanoi} proved the truncated inequality
	using Ahlfors' theory of covering surfaces.
	When the generic log canonical bundle is ample, one can absorb
	the small multiple of an ample height in that inequality to obtain
	the coefficient $1+\eps$. Chen \cite{Chen} gave another proof
	on fibred surfaces. See also the correction in \cite{ChenErr}.
	We shall work directly on a stable model and estimate the dependence
	of the error on $\eps$.
	
	Let $B$ be a smooth connected projective complex curve, $k=\mathbb C(B)$,
	and $f:X\to B$ a projective family with smooth geometrically connected
	generic fibre $X_k$ of genus $g$. Fix a reduced effective divisor $D$ on $X$.
	A map $\nu:C\to X$ from a smooth connected projective curve is
	\emph{horizontal} if $\tau=f\circ\nu$ is nonconstant. Throughout,
	$\nu$ is horizontal, $d=\deg\tau$, and $\nu(C)\not\subset\supp D$.
	For a finite set $S\subset B$ containing all singular-fibre values, put
	\begin{equation}\label{eq:A}
		A=(\tau^{-1}S\cup\nu^{-1}D)_{\red},\qquad
		i_X(\nu,D)=\#\nu^{-1}(\supp D).
	\end{equation}
	Here $|A|=\deg A$. Distinct points of $C$ over the same point of $D$
	count separately.
	
	\newpage
	To measure the zeros of the differential of $\nu$, put
	\[
	r_p=\length_{\OO_{C,p}}(\Omega^1_{C/X})_p,\qquad
	R_D=\sum_{\nu(p)\notin\supp D}r_p\,p,\qquad
	R_\nu=\sum_{p\notin A}r_p\,p .
	\]
	The dependence of $R_\nu$ on $S$ will be understood. The surjection
	$\Omega^1_{C/B}\twoheadrightarrow\Omega^1_{C/X}$ gives
	$0\le r_p\le e_p(\tau)-1$ even when $X$ is singular at $\nu(p)$.
	In coordinates $(z,w)$ at $\nu(p)$ with $w$ a parameter from $B$,
	\begin{equation}\label{eq:length}
		r_p=\min\{\ord_p d(z\circ\nu),\ord_p d\tau\}.
	\end{equation}
	In particular, vertical tangency at an immersed point contributes
	nothing to either divisor.
	
	For a fixed stable pointed family and $0<c<1$,
	Proposition~\ref{prop:comparison} constructs a metric independent of $\nu$.
	Its curvature bound holds in every tangent direction, uniformly near
	nodes and markings.
	The error is bounded by $A_1(1-c)^{-1}f^*\beta$, where $\beta$
	has finite area on the base. We take $c=(1+\eps)^{-1}$.
	
	\begin{theorem}[Stable families]\label{thm:stable}
		Let $f$ be a stable $n$-pointed family with $2g-2+n>0$, let $D$ be
		the sum of the marked sections and put $L=\Krel(D)$.
		There is a constant $M$, depending only on the pointed family and $S$,
		such that for every $\eps>0$ and every horizontal map $\nu$ as above,
		\begin{equation}\label{eq:stable}
			\deg_C\nu^*L\le(1+\eps)\bigl(2g(C)-2+|A|-\deg R_\nu\bigr)
			+M\,\eerr\,d .
		\end{equation}
	\end{theorem}
	
	To read Theorem~\ref{thm:stable} as a height bound, normalize by the
	degree of the cover \cite[Remark~1.2]{Chen}. Riemann--Hurwitz gives
	\begin{equation}\label{eq:height}
		h_L(\nu)=\frac{\deg_C\nu^*L}{d},\qquad
		\Delta(\nu)=\frac{2g(C)-2}{d}=2g(B)-2+\frac{\deg\Ram(\tau)}{d}.
	\end{equation}
	If $C$ is the normalization of the image of $\nu$, then $d$ is
	the degree of the corresponding point and $\Delta(\nu)$ is its
	geometric discriminant. For arbitrary $\nu$ put
	\[
	q_D(\nu)=\Delta(\nu)+\frac{i_X(\nu,D)-\deg R_D}{d},
	\qquad s_+=\max\{s,0\}\quad(s\in\mathbb R).
	\]
	We shall see that $q_D$ is unchanged by finite reparametrization.
	
	\begin{corollary}\label{cor:stable}
		In Theorem~\ref{thm:stable}, put $N=M+|S|$ and $q=q_D(\nu)$. Then
		\begin{equation}\label{eq:sqrt}
			h_L(\nu)\le (1+\eps)q+N\,\eerr\quad(\eps>0),\qquad
			h_L(\nu)\le q+(1+4N)\sqrt{1+q_+}.
		\end{equation}
	\end{corollary}
	
	\begin{proof}
		Every point above $S$ outside $\nu^{-1}D$ adds $1+r_p$ to the
		difference between the two corrected counts. Thus
		\begin{equation*}
			|A|-\deg R_\nu
			=i_X(\nu,D)-\deg R_D+
			\sum_{\substack{\tau(p)\in S\\ \nu(p)\notin\supp D}}(1+r_p)
			\le i_X(\nu,D)-\deg R_D+d|S|.
		\end{equation*}
		Divide \eqref{eq:stable} by $d$ and use $1+\eps\le(1+\eps)^2/\eps$.
		For $0<\eps\le1$ the error is at most $4N/\eps$.
		Taking $\eps=(1+q_+)^{-1/2}$ proves the second inequality.
	\end{proof}
	
	Omitting $\deg R_D$ gives the logarithmic $1+\eps$ inequality.
	For $D=0$ this includes $h_{\Krel}(\nu)\le(1+\eps)\Delta(\nu)+O_\eps(1)$.
	The term $\deg R_D/d$ can be unbounded even for points of degree two
	(Example~\ref{ex:sharp}).
	Related corrections occur in McQuillan's tautological inequality
	\cite[Remark~0.2.4 and Theorem~0.2.5]{McQ} and its logarithmic form
	\cite[Theorem~1.2]{VT}. For points of bounded degree, Peng
	\cite[Theorem~8.1, (31)]{Peng} includes the local lengths of relative
	differentials away from the boundary and the bad fibres. For curve
	targets the constants in \eqref{eq:sqrt} are uniform in the degree.
	
	The points of $D_k=D|_{X_k}$ need not be $k$-rational. When
	$2g-2+\deg D_k>0$, a finite base change splits the markings and gives
	a stable model. After enlarging $S$ as in Lemma~\ref{lem:descent},
	both $\deg K_C(A)$ and $\deg R_\nu$ scale by the degree of the
	induced cover of $C$.
	We remove $S$ from the estimate only after descending to $X$.
	
	\newpage
	\begin{theorem}[Normal models]\label{thm:normal}
		Let $X$ be a normal projective surface, $D$ a reduced effective Weil
		divisor and $L$ a $\QQ$-Cartier divisor with
		$L|_{X_k}\sim_{\QQ}K_{X_k}+D_k$.
		There is a constant $N\ge0$ depending only on $f,D,L$ such that
		for every horizontal $\nu$ as above and every $\eps>0$,
		\begin{equation}\label{eq:normal}
			\deg_C\nu^*L\le (1+\eps)\bigl(2g(C)-2+i_X(\nu,D)-\deg R_D\bigr)
			+N\,\eerr\,d .
		\end{equation}
		In particular, with $q=q_D(\nu)$,
		\[
		h_L(\nu)\le q+(1+4N)\sqrt{1+q_+}.
		\]
		No restriction on the degree of $K_{X_k}+D_k$ is needed.
	\end{theorem}
	
	Changing the extension $L$ alters the normalized height by $O(1)$.
	Corollaries~\ref{cor:weights} and \ref{cor:iso} give uniformity in real
	weights on a smooth model and coefficient one for isotrivial pairs,
	respectively.
	
	We record two properties of the correction. Let $\pi:C'\to C$ be a
	finite map of smooth connected projective curves and let $p'\mapsto p$
	have ramification index $e$. In a parameter $u$ at $p$ the image of
	$\nu^*\Omega^1_X\to K_C$ is generated locally by $u^{r_p}\,du$.
	Its pullback generates the image for $\nu\circ\pi$ by the chain rule,
	so $r'_{p'}=e(r_p+1)-1$. Put $A_D=(\nu^{-1}D)_{\red}$.
	With primes denoting the data of $\nu\circ\pi$, Riemann--Hurwitz gives
	\[
	K_{C'}(A'_D-R'_D)\simeq\pi^*K_C(A_D-R_D).
	\]
	Indeed, above $A_D$ the reduced divisor absorbs the ramification,
	and elsewhere $R'_D$ absorbs it. Dividing degrees by
	$d\deg\pi$ proves $q_D(\nu\circ\pi)=q_D(\nu)$.
	
	If $X$ is smooth and $D$ has simple normal crossings, then
	\[
	\operatorname{im}\bigl(\nu^*\Omega^1_X(\log D)\longrightarrow
	K_C(A_D)\bigr)=K_C(A_D-R_D).
	\]
	At a contact, a local equation of a branch of $D$ pulls back to
	$u^m$ times a unit, with $m>0$. Its logarithmic differential has
	nonzero residue $m$ and generates $K_C(A_D)$ there. Away from $A_D$
	the equality follows from the definition of $r_p$. Thus $d q_D(\nu)$
	is the degree of the tautological quotient on the logarithmic
	cotangent lift. See Gasbarri \cite{Gasbarri} and Chen \cite{Chen},
	in particular (3.3)--(3.6) in the text preceding the erratum \cite{ChenErr}.
	
	\section{Proof of Theorem \texorpdfstring{\ref{thm:stable}}{1.1}}\label{sec:metric}
	
	Put $\Bcirc=B\setminus S$ and $Y=f^{-1}(\Bcirc)\setminus D$.
	Identify real $(1,1)$-forms with their Hermitian matrices.
	A metric $h$ on $L|_Y=\omega_{Y/\Bcirc}$ induces the dual fibre metric
	$\gamma=\ii a\,dz\wedge d\bar z$ of curvature
	$K_\gamma=-a^{-1}\partial_z\partial_{\bar z}\log a$.
	In a holomorphic frame $\ell$ of $L$,
	\begin{equation}\label{eq:vertical}
		a=\norm{dz}_h^{-2},\qquad
		\Omega=2\pi c_1(L,h)=-\ii\partial\bar\partial\log\norm{\ell}_h^2,
		\qquad \Omega_{\verti}=-K_\gamma\gamma .
	\end{equation}
	
	\begin{lemma}\label{lem:local}
		Locally over $B$, there is a smooth metric $h$ on $L|_Y$ with
		$\Omega_{\verti}>0$, dual to the cusp and annulus metrics near markings
		and nodes.
	\end{lemma}
	
	\begin{proof}
		Fix $b\in B$ and a local parameter $t$ at $b$. By stability the
		normalization of $X_b$, punctured at the markings and node branches,
		admits a complete hyperbolic metric of finite area.
		
		Extend each marked cusp coordinate $x$ as a local equation of its section.
		At a node write $xy=\kappa t^e$, $e\ge1$, $\kappa\ne0$, absorbing
		a unit into $x$ \cite[Tag 0CBY]{Stacks}. For branch cusp coordinates
		$xu_1(x),yu_2(y)$ the change
		\begin{equation}\label{eq:units}
			(x,y)\longmapsto
			\left(\frac{xu_1(x)u_2(0)}{u_2(y)},\frac{yu_2(y)u_1(0)}{u_1(x)}\right)
		\end{equation}
		realizes both and multiplies $\kappa$ by $u_1(0)u_2(0)$.
		
		After \eqref{eq:units} the relative form $dx/x=-dy/y$ generates
		$\Krel$ by adjunction. At a marking $dx/x$ generates $L$.
		Put $r=-\log|x|$ and, at a node, $s=-\log|\kappa t^e|$.
		Use the models of Obitsu--Wolpert \cite[\S2, (2)]{OW},
		\begin{equation}\label{eq:modelmetric}
			\norm{dx/x}_h^2=2/\rho,\qquad
			\rho=\begin{cases}
				r^{-2}&\text{at a marking},\\
				(\pi/s)^2\csc^2(\pi r/s)&\text{at a node}.
			\end{cases}
		\end{equation}
		\newpage
		In the fibre coordinate $x$ the coefficient of $\gamma$ is
		$a^{(x)}=\rho/(2|x|^2)$. In both cases
		\[
		\partial_x\partial_{\bar x}\log a^{(x)}
		=\frac{\partial_r^2\log\rho}{4|x|^2}
		=\frac{\rho}{2|x|^2}=a^{(x)}.
		\]
		Hence $\Omega_{\verti}=\gamma$ by \eqref{eq:vertical}.
		
		Extend the dual metric smoothly from the compact core of $X_b$.
		Interpolate its weights with \eqref{eq:modelmetric} on fixed annuli
		$R\le r\le2R$, using $s-r$ at the opposite end. At a marking the
		central weights agree. At a node,
		\begin{equation}\label{eq:P}
			\log\rho=-2\log r+2P(r/s),\qquad
			P(q)=\log\frac{\pi q}{\sin\pi q}=O(q^2)\quad(q\to0).
		\end{equation}
		On fixed annuli the correction in \eqref{eq:P} is $O(s^{-2})$ in fibre
		$C^2$. The interpolated weights therefore converge in that norm to
		the central weight, so $\Omega_{\verti}>0$ on a smaller disk.
	\end{proof}
	
	Choose a smooth positive form $\beta$ on $\Bcirc$ equal near each
	$b\in S$ to
	\begin{equation}\label{eq:beta}
		\beta=\frac{\ii\,dt\wedge d\bar t}{2|t|^2\log^2(1/|t|)} .
	\end{equation}
	
	\begin{lemma}\label{lem:uniform}
		There is a global $h$ such that every point of $Y$ is the centre of
		a quasi-coordinate chart $(z,w)$ of fixed radius, with $w$ a parameter
		on a local cover of the base. In these charts
		\begin{equation}\label{eq:uniform}
			K^{-1}\le a,\ \Omega_{z\bar z},\ (f^*\beta)_{w\bar w}\le K,\qquad
			\norm{a}_{C^2}+\norm{\Omega}_{C^2}+\norm{f^*\beta}_{C^2}\le K
		\end{equation}
		for a fixed $K$. In particular $-K_\gamma\ge K^{-2}$.
		The maps from the bidisk to $Y$ need only be locally biholomorphic.
	\end{lemma}
	
	\begin{proof}
		Glue the weights of Lemma~\ref{lem:local} by a partition of unity on
		$B$, with just one patch near each $b\in S$. Vertical curvature
		averages linearly. Away from the ends use compactness.
		
		Near $S$, rescale the base coordinate, also over the compact fibre
		cores, keeping the fibre coordinate unscaled. Away from $S$, use
		ordinary base coordinates, including in marked cusps.
		Deep in a cusp or neck, also rescale $x$. On $|z|,|w|<1/10$ set
		\begin{equation}\label{eq:charts}
			t=t_0 e^{\Lambda_0 w},\qquad \Lambda_0=-\log|t_0|,\qquad
			x=x_0e^{r_0z},\qquad r_0=-\log|x_0|.
		\end{equation}
		By \eqref{eq:beta}, $(f^*\beta)_{w\bar w}=1/[2(1-\Real w)^2]$
		near $S$. Derivatives of order $j\le4$ in \eqref{eq:charts} are
		bounded by $u^j e^{-0.9u}$ for $u=\Lambda_0,r_0$, respectively.
		
		At a node interchange $x,y$ if needed so that $r_0\le s_0/2$, where
		$s_0=-\log|\kappa t_0^e|$. Since $r=r_0(1-\Real z)$,
		$s=s_0-e\Lambda_0\Real w$ and $e\Lambda_0/s_0\to1$, for large $s_0$
		and $r_0\ge4R$ we have $s-r>2R$, $r/s<3/4$ and
		\begin{equation}\label{eq:deep}
			\log a=-\log2-2\log(1-\Real z)+2P(r/s).
		\end{equation}
		Since $P$ is smooth on $[0,3/4]$, \eqref{eq:deep} gives a uniform
		$C^4$ bound.
		For the mixed derivatives on a fixed transition annulus keep $x$
		unscaled. Write $P(q)=q^2P_0(q)$, with $P_0$ smooth at zero, and
		$\sigma=s/s_0=1-(e\Lambda_0/s_0)\Real w$. Then
		\[
		P(r/s)=s_0^{-2}r^2\sigma^{-2}P_0\bigl(r/(s_0\sigma)\bigr).
		\]
		On the annulus, $r$ has bounded derivatives and $\sigma$ is bounded
		away from zero. All real derivatives of this expression in $x,w$
		through order four are $O(s_0^{-2})$, also after multiplication by
		the fixed cutoff. The other end is treated in $y,w$. The smooth
		extension from the compact core has bounded derivatives in these
		charts by \eqref{eq:charts}. Convergence to the central metric gives
		the two vertical lower bounds in \eqref{eq:uniform}.
		
		In a single cusp chart \eqref{eq:deep} holds with $P=0$.
		For $x_\alpha=xv_\alpha(x,t)$ with $v_\alpha$ a unit, the weight in
		the common frame $dx/x$ differs from $-\log2-2\log r$ by
		\begin{equation}\label{eq:overlap}
			-2\log\left(1-\frac{\log|v_\alpha|}{r}\right)
			+\log|1+x\partial_x\log v_\alpha|^2 .
		\end{equation}
		On relatively compact overlaps, \eqref{eq:charts} bounds
		\eqref{eq:overlap} in $C^4$. Only this remainder multiplies
		derivatives of the partition. The glued $a$ is a weighted geometric
		mean and $\Omega_{z\bar z}$ a weighted arithmetic mean, so both retain
		their lower bounds. Equation \eqref{eq:vertical} gives the $C^2$
		bounds in \eqref{eq:uniform}, hence
		$-K_\gamma=\Omega_{z\bar z}/a\ge K^{-2}$.
	\end{proof}
	
	\newpage
	Following Cheung \cite[\S5, p.~112]{Cheung}, add a large base term
	while preserving the fibre metric,
	\begin{equation}\label{eq:GT}
		G_T=\lambda\Omega+Tf^*\beta,\qquad \lambda\Omega_{\verti}=\gamma .
	\end{equation}
	Write $H_G(v)=R^G(v,\bar v,v,\bar v)/G(v,\bar v)^2$ for the Chern
	holomorphic sectional curvature.
	For a Hermitian form $F$ abbreviate $F(v,\bar v)$ to $F(v)$.
	
	\begin{proposition}\label{prop:comparison}
		There are constants $A_0,A_1>0$, depending only on the fixed metrics
		of Lemma~\ref{lem:uniform}, with the following property. For $0<c<1$ set
		\[
		T=\frac{A_0}{1-c},\qquad C_c=\frac{A_1}{1-c}.
		\]
		Then $G=G_T$ is positive definite and, for every $0\ne v\in T^{1,0}Y$,
		\begin{equation}\label{eq:target}
			-H_G(v)G(v)\ge c\,\Omega(v)-C_c(f^*\beta)(v).
		\end{equation}
	\end{proposition}
	
	\begin{proof}
		In the charts of Lemma~\ref{lem:uniform} write
		\begin{equation}\label{eq:matrix}
			G_T=\begin{pmatrix}a&b\\\bar b&q+Th_B\end{pmatrix},
			\qquad h_B=(f^*\beta)_{w\bar w},\qquad Q_T=q+Th_B-|b|^2/a .
		\end{equation}
		By \eqref{eq:uniform}, $\lambda=a/\Omega_{z\bar z}$ and $a,b,q,h_B$
		are uniformly $C^2$.
		Take $T_0\ge1$ so large that $Q_T\ge T/(2K)$ for $T\ge T_0$.
		For $v=(\xi,\zeta)$ put $x=|\xi|$, $y=|\zeta|$. From the Schur complement
		in \eqref{eq:matrix} and the inverse matrix we obtain
		\[
		G_T(v)\asymp x^2+Ty^2,\qquad
		G_T^{-1}=\begin{pmatrix} O(1)&O(T^{-1})\\
			O(T^{-1})&O(T^{-1})\end{pmatrix}.
		\]
		All bounds here and below are uniform in the chart and in $T\ge T_0$.
		
		The Chern formula \cite[Ch.~V, Theorem~12.4]{Demailly} and
		\eqref{eq:matrix} give
		\begin{equation}\label{eq:schur}
			\begin{aligned}
				a^2H_{G_T}(\partial_z)
				&=-a_{z\bar z}+(a_z,b_z)G_T^{-1}(a_z,b_z)^*\\
				&=a^2K_\gamma+|b_z-(b/a)a_z|^2/Q_T .
			\end{aligned}
		\end{equation}
		Set $\delta=1-c$ and consider the quartic form
		\[
		P_T(v)=-R^{G_T}(v,\bar v,v,\bar v)-c\,\Omega(v)G_T(v).
		\]
		By \eqref{eq:vertical} and \eqref{eq:schur} there are
		$\kappa_0>0$ and $C_0>0$ such that
		\begin{equation}\label{eq:verticalquartic}
			P_T(\xi,0)=\left(\delta a\Omega_{z\bar z}
			-\frac{|b_z-(b/a)a_z|^2}{Q_T}\right)x^4
			\ge(\kappa_0\delta-C_0/T)x^4 .
		\end{equation}
		Choose $A_0\ge\max\{T_0,2C_0/\kappa_0\}$ and take $T=A_0/\delta$.
		
		We distinguish terms linear in $\zeta,\bar\zeta$ from those of
		higher degree in these variables. Extend $v$ with constant
		components in the chart. Let $D_T(v)$ be the row with entries
		$\sum_i v_i\partial_v(G_T)_{i\bar j}$, for $j=z,w$. Then
		\[
		R^{G_T}(v,\bar v,v,\bar v)
		=-\partial_v\partial_{\bar v}G_T(v)
		+D_T(v)G_T^{-1}D_T(v)^* .
		\]
		Since $h_B$ depends only on $w,\bar w$, the base term contributes
		$-T|\zeta|^4\partial_w\partial_{\bar w}h_B$ to the first summand, and
		\[
		D_T(v)=D_0(v)+T\zeta^2(\partial_w h_B)(0,1).
		\]
		Here $D_0$ is formed from $\lambda\Omega$ and its coefficients
		are bounded. Each term involving the added row or its adjoint uses
		the second row or column of $G_T^{-1}$, whose entries are $O(T^{-1})$.
		Thus all coefficients involving exactly one factor $\zeta$ or
		$\bar\zeta$ are $O(1)$, and those with at least two such factors
		are $O(T)$. These bounds also hold for $\Omega(v)G_T(v)$.
		
		It follows from \eqref{eq:verticalquartic} and $2xy^3\le x^2y^2+y^4$
		that
		\begin{equation}\label{eq:mixed}
			P_T(v)\ge \tfrac12\kappa_0\delta x^4
			-C_1 x^3y-C_2T(x^2+y^2)y^2 .
		\end{equation}
		Young's inequality bounds $C_1x^3y$ by
		$\kappa_0\delta x^4/2+C_1^2x^2y^2/(2\kappa_0\delta)$.
		Since $T=A_0/\delta$ and $G_T(v)\gg x^2+y^2$, we obtain
		\[
		\frac{P_T(v)}{G_T(v)}\ge -\frac{C_3}{\delta}y^2
		\ge -\frac{KC_3}{\delta}(f^*\beta)(v).
		\]
		This proves \eqref{eq:target} with $A_1=KC_3$.
	\end{proof}
	
	\newpage
	Fix $G$ as in Proposition~\ref{prop:comparison}. Put $U=C\setminus A$,
	$U_0=U\setminus\supp R_\nu$ and $\eta=\nu^*G$. On $U_0$, the Gauss
	inequality for $d\nu(T_C)\subset\nu^*T_Y$
	\cite[Ch.~V, (14.6)]{Demailly} and \eqref{eq:target} yield
	\begin{equation}\label{eq:gauss}
		(-K_\eta)\eta\ge c\,\nu^*\Omega-C_c\,\tau^*\beta .
	\end{equation}
	Indeed the curvature of this holomorphic line subbundle is the
	restriction of the Chern curvature minus the squared norm of the
	second fundamental form. This gives $K_\eta\le H_G(d\nu(\partial_u))$
	in a local parameter $u$ and requires no K\"ahler assumption on $G$.
	
	At a zero of $d\nu$ of order $m$ in $U$,
	$u^{-m}d\nu(\partial_u)$ is holomorphic and nonzero in a local
	coordinate $u$. Thus $\eta$ induces a smooth metric over $U$ on
	\begin{equation}\label{eq:E}
		E=T_C(-A+R_\nu),\qquad
		\deg E^\vee=2g(C)-2+|A|-\deg R_\nu .
	\end{equation}
	
	\begin{lemma}\label{lem:ends}
		At $p\in A$ take a local parameter $u$ and put $\Lambda=\log(1/|u|)$.
		In nonvanishing frames of $\nu^*L,E^\vee$, let $\Phi,\Psi$ denote
		minus the logarithms of the squared norms. Then
		\begin{equation}\label{eq:weights}
			\Phi=\begin{cases}
				-2\log\Lambda+O(1)&\text{over a node or marking},\\
				O(1)&\text{elsewhere},
			\end{cases}
			\qquad \Psi=-2\log\Lambda+O(1).
		\end{equation}
	\end{lemma}
	
	\begin{proof}
		At a node $r=j_1\Lambda+O(1)$, $s-r=j_2\Lambda+O(1)$,
		where $j_1,j_2>0$ are the orders of $x,y$.
		Thus $r/s\to j_1/(j_1+j_2)$. By \eqref{eq:modelmetric} and
		\eqref{eq:overlap}, $\Phi=-2\log\Lambda+O(1)$ at nodes and markings,
		and $\Phi$ is bounded on the compact core.
		
		In the frame dual to $u\partial_u$,
		$\Psi=\log\norm{d\nu(u\partial_u)}_G^2$.
		If $t$ or $x$ in \eqref{eq:charts} pulls back to $\xi=u^jv(u)$,
		$j>0$, $v(0)\ne0$, the corresponding component has size
		\begin{equation}\label{eq:logcomp}
			\frac{|u\xi'(u)/\xi(u)|}{\log(1/|\xi(u)|)}
			=\frac{|j+O(u)|}{j\Lambda+O(1)}\asymp\Lambda^{-1}.
		\end{equation}
		At each $p\in A$, \eqref{eq:logcomp} applies to $t$ over $S$ or to
		$x$ at a marking. Unscaled components are $O(|u|)$, so
		\eqref{eq:matrix} gives $\norm{d\nu(u\partial_u)}_G^2\asymp\Lambda^{-2}$.
		Taking logarithms gives \eqref{eq:weights}.
		The constants here may depend on the branch. Only the order of
		growth enters the calculation of the curvature masses.
	\end{proof}
	
	\begin{lemma}\label{lem:mass}
		The forms in \eqref{eq:gauss} have finite total variation and
		\begin{gather}
			\int_U\nu^*\Omega=2\pi\deg_C\nu^*L,\qquad
			\int_U\tau^*\beta=d\int_{\Bcirc}\beta,\label{eq:massL}\\
			\frac1{2\pi}\int_{U_0}(-K_\eta)\eta
			=2g(C)-2+|A|-\deg R_\nu .\label{eq:massK}
		\end{gather}
	\end{lemma}
	
	\begin{proof}
		By \eqref{eq:beta}, $\beta$ has finite area. Change of variables
		gives the base integral. By \eqref{eq:uniform} and \eqref{eq:GT},
		$\Omega\ge-K_0f^*\beta$ with $K_0=TK^2$.
		Locally write $\beta=\ii\partial\bar\partial\chi$, with
		$\chi=-2\log\log(1/|t|)$ near $S$. Since
		$\ii\partial\bar\partial\Phi=\nu^*\Omega$ and
		$\ii\partial\bar\partial\Psi=(-K_\eta)\eta$ on $U_0$,
		\eqref{eq:gauss} implies that
		\begin{equation}\label{eq:psh}
			\Phi+K_0\chi\circ\tau,\qquad
			\Psi+(cK_0+C_c)\chi\circ\tau,\qquad \chi\circ\tau
		\end{equation}
		are subharmonic near each puncture. By Lemma~\ref{lem:ends}, all
		three are bounded above and $O(1+\log\Lambda)$. They extend with
		zero Lelong number \cite[I, Th.~5.23 and III, (6.9c)]{Demailly}.
		
		Subtracting the base terms in \eqref{eq:psh} leaves finite signed
		measures without atoms at $A$. Both metrics are smooth at interior
		zeros of $d\nu$.
		For either bundle the difference of the weight and a smooth
		reference weight is a global locally integrable function on $C$.
		The integral of its $\ii\partial\bar\partial$ vanishes by Stokes'
		theorem for currents. Thus the masses are $2\pi\deg_C\nu^*L$ and
		$2\pi\deg E^\vee$, respectively.
		Equation \eqref{eq:E} yields \eqref{eq:massL} and \eqref{eq:massK}.
	\end{proof}
	
	\begin{proof}[Proof of Theorem~\ref{thm:stable}]
		Fix $\eps>0$ and set $c=(1+\eps)^{-1}$ in
		Proposition~\ref{prop:comparison}. Integrating \eqref{eq:gauss} via
		Lemma~\ref{lem:mass} and dividing by $2\pi c$ yields
		\begin{equation}\label{eq:int}
			\deg_C\nu^*L\le
			\frac{2g(C)-2+|A|-\deg R_\nu}{c}
			+\frac{C_c d}{2\pi c}\int_{\Bcirc}\beta .
		\end{equation}
		Since $C_c/c=A_1/[c(1-c)]=A_1(1+\eps)^2/\eps$,
		\eqref{eq:stable} follows with
		\[
		M=\frac{A_1}{2\pi}\int_{\Bcirc}\beta .
		\]
		The metrics $h,\beta$ and the constant $A_1$ were fixed before
		$\nu$ and $\eps$ were chosen.
	\end{proof}
	
	\newpage
	\section{Descent and applications}\label{sec:descent}
	
	\begin{lemma}\label{lem:descent}
		Let $X,D$ be as in Theorem~\ref{thm:normal} and $j:B'\to B$ a finite
		cover of smooth projective curves, \'etale off $S$. Let $(X',D')$
		be a normal projective model of the base change of $(X,D)$,
		unchanged off $S'=j^{-1}S$. If the $\QQ$-Cartier divisors $L'$ and
		$L$ agree up to $\QQ$-linear equivalence on the common generic fibre,
		a bound of the form \eqref{eq:stable} on $X'$ descends to $X$ with
		the same leading coefficient.
	\end{lemma}
	
	\begin{proof}
		Let $C'$ normalize a component of $C\times_B B'$, with projections
		$p:C'\to C$, $\tau':C'\to B'$ of degrees $r,d'$.
		Then $d'\deg j=rd$, and $\nu':C'\to X'$ extends by properness.
		
		By \eqref{eq:A}, $A'=(p^{-1}A)_{\red}$. Off $S$, both $p$ and
		$X'\to X$ are \'etale. Hence \eqref{eq:length} and
		$\Ram(p)=p^*A-A'$ give
		\begin{equation}\label{eq:rh}
			R_{\nu'}=p^*R_\nu,\qquad
			2g(C')-2+|A'|=r\bigl(2g(C)-2+|A|\bigr).
		\end{equation}
		Both zero divisors in \eqref{eq:rh} omit the points over the
		exceptional base values. No comparison of the two differentials
		at a point where the model changes is needed.
		
		Let $W$ be the normalization of the closure of the graph of
		$X'\dashrightarrow X\times_B B'$, with projections $a:W\to X'$,
		$b:W\to X$ and structure map $f_W:W\to B'$. A positive integral
		multiple of $a^*L'-b^*L$ is Cartier and trivial on the generic fibre.
		The divisor of a rational section trivializing it there, divided by
		that multiple, gives a vertical $\QQ$-Cartier representative $V$.
		Choose an effective divisor $J$ on $B'$ with
		$-f_W^*J\le V\le f_W^*J$ by bounding the coefficients on the finitely
		many fibres meeting $\supp V$. The lift of $C'$ to $W$ extends
		by properness. Since it is horizontal, we may pull back both
		inequalities to obtain
		\begin{equation}\label{eq:graph}
			\left|\deg_{C'}(\nu')^*L'-r\deg_C\nu^*L\right|\le d'\deg J .
		\end{equation}
		For any bound on $X'$ with leading coefficient $\alpha$ and
		error $E'd'$, equations \eqref{eq:rh} and \eqref{eq:graph} give
		\[
		\deg_C\nu^*L\le\alpha\bigl(2g(C)-2+|A|-\deg R_\nu\bigr)
		+\frac{E'+\deg J}{\deg j}\,d .
		\]
		In particular the graph contributes an error independent of $\eps$.
	\end{proof}
	
	\begin{proof}[Proof of Theorem~\ref{thm:normal}]
		Suppose first that $2g-2+\deg D_k>0$. Split the markings by a
		finite cover. By stable reduction for pointed curves
		\cite[Theorem~2.7]{Knudsen}, a further finite cover gives a stable
		model. Denote the composite by $j:B'\to B$ and take
		$L'=\omega_{X'/B'}(D')$ on the stable model. Include in $S$ the
		branch values of $j$, the singular-fibre values of both models
		viewed on $B$, the images of vertical components of $D$ and the
		values where the two pairs differ after base change. None of these
		choices depends on $\nu$ or $\eps$.
		
		Apply Theorem~\ref{thm:stable} over $B'$ with its constant $M'$ and
		use Lemma~\ref{lem:descent}. By the count in the proof of
		Corollary~\ref{cor:stable}, replacing $|A|-\deg R_\nu$ by
		$i_X(\nu,D)-\deg R_D$ costs at most $d|S|$ inside the parentheses.
		Thus \eqref{eq:normal} holds with
		\[
		N=\frac{M'+\deg J}{\deg j}+|S|,
		\]
		since $(1+\eps)^2/\eps\ge 1+\eps$.
		
		Otherwise let $e_0=2-2g-\deg D_k\ge0$ and take an ample Cartier
		divisor $H$ of generic degree $b$. Then $(bL+e_0H)|_{X_k}\sim_\QQ0$
		by Riemann--Roch in genus zero and by $D_k=0$, $K_{X_k}\sim0$ in
		genus one. Comparing $bL+e_0H$ with $0$ in \eqref{eq:graph} gives
		$b\deg_C\nu^*L+e_0\deg_C\nu^*H=O(d)$, so $\deg_C\nu^*L\le C_0d$.
		If $e_0=0$, this gives $|h_L(\nu)|=O(1)$.
		Since $R_D\le\Ram(\tau)$, one has
		\begin{equation}\label{eq:lower}
			2g(C)-2-\deg R_D\ge 2g(C)-2-\deg\Ram(\tau)
			=d(2g(B)-2).
		\end{equation}
		Taking $C_0\ge0$, we may therefore use
		$N=C_0+\max\{0,2-2g(B)\}$ in \eqref{eq:normal}.
		In both cases the square-root estimate follows by the same choice
		of $\eps$ as in Corollary~\ref{cor:stable}.
	\end{proof}
	
	\newpage
	\begingroup
	\setlength{\abovedisplayskip}{7pt plus 1pt minus 2pt}
	\setlength{\belowdisplayskip}{7pt plus 1pt minus 2pt}
	\begin{corollary}[Real weights]\label{cor:weights}
		On a smooth model fix distinct horizontal prime divisors
		$D_1,\ldots,D_n$. For $\mathbf a\in[0,1]^n$ put
		\begin{equation}\label{eq:real}
			L_{\mathbf a}=K_{X/B}+\sum_{j=1}^n a_jD_j,\qquad
			w_{\mathbf a}(p)=\max\bigl(\{a_j:\nu(p)\in D_j\}\cup\{0\}\bigr).
		\end{equation}
		For $\nu(C)\not\subset\bigcup_j D_j$ define
		\[
		q_{\mathbf a}=\frac{1}{d}\left(2g(C)-2+
		\sum_{p\in C}\bigl(w_{\mathbf a}(p)-(1-w_{\mathbf a}(p))r_p\bigr)\right).
		\]
		There is a constant $N\ge0$, independent of $\mathbf a,\nu$ and
		$\eps>0$, such that
		\begin{equation}\label{eq:weighted}
			h_{L_{\mathbf a}}(\nu)\le(1+\eps)q_{\mathbf a}+N\,\eerr,\qquad
			h_{L_{\mathbf a}}(\nu)\le q_{\mathbf a}+(1+4N)\sqrt{1+(q_{\mathbf a})_+}.
		\end{equation}
	\end{corollary}
	
	\begin{proof}
		Apply Theorem~\ref{thm:normal} to all subsums of the $D_j$,
		including the empty sum, and take the largest of the finitely many
		constants $N$. For $0<t<1$ use \eqref{eq:normal} with
		$D(t)=\sum_{a_j\ge t}D_j$. Fix $\eps$ and integrate in $t$.
		The divisor $D_j$ occurs for a set of parameters of length $a_j$.
		At a point $p$ the integrand in the corrected count is $1$ for
		$t\le w_{\mathbf a}(p)$ and $-r_p$ for $t>w_{\mathbf a}(p)$.
		Its integral is $w_{\mathbf a}(p)-(1-w_{\mathbf a}(p))r_p$.
		This proves the first bound. Now take
		$\eps=(1+(q_{\mathbf a})_+)^{-1/2}$.
	\end{proof}
	
	\begin{corollary}[Isotrivial pairs]\label{cor:iso}
		If $(X_k,D_k)$ becomes constant after finite base change,
		then $h_L(\nu)\le q_D(\nu)+N$ for a constant $N$ depending only
		on $f,D,L$.
	\end{corollary}
	
	\begin{proof}
		On $(F,E_0)\times B$ put $L=\pr_1^*(K_F+E_0)$ and $\nu=(u,\tau)$.
		If $u$ is constant, $\deg_C\nu^*L=0$ and \eqref{eq:lower} gives
		the bound with error $d\max\{0,2-2g(B)\}$. Otherwise
		Riemann--Hurwitz gives
		\begin{equation}\label{eq:iso}
			\deg_C u^*(K_F+E_0)=2g(C)-2+\#u^{-1}E_0-
			\sum_{p\notin u^{-1}E_0}\ord_p du .
		\end{equation}
		The sum dominates $\deg R_D$ by \eqref{eq:length}. In general, pass
		to a product over a finite cover and choose $S$ as in Theorem~\ref{thm:normal}.
		Replacing $i_{X'}(\nu',D')-\deg R_{D'}$ by $|A'|-\deg R_{\nu'}$
		can only increase the bound. Apply Lemma~\ref{lem:descent} with $\alpha=1$
		and the count in Corollary~\ref{cor:stable}.
	\end{proof}
	
	\begin{example}[Sharpness]\label{ex:sharp}
		Mark $x=0,1,\infty$ on $\PP^1_x\times\PP^1_t$, with $S=\varnothing$
		and $L=\pr_1^*\OO(1)$. For $x=t^m$, the height $m$, $m+2$ contacts
		and $R_\nu=0$ force a leading coefficient $\ge1$ as $m\to\infty$.
		
		On Peng's double cover \cite[\S9.3]{Peng}, $x=v^3$ gives an
		unbounded normalized correction. We choose $x$ to obtain \eqref{eq:sharp}.
		On the smooth model $C$ of $v^2=1-t^m$, $m\ge3$ odd, put
		\begin{equation}\label{eq:peng}
			\nu=(x,t),\qquad x=\frac{1}{3}\left(\frac{4v^2}{(v-1)^2}-1\right).
		\end{equation}
		Since $v\mapsto-v$ changes $x$, the point has degree two.
		The branch values of $t$ are the $m$-th roots of unity and
		$\infty$, so $2g(C)-2=m-3$.
		The degree-two function $x(v)$ takes the values $0,1,\infty$
		on $\{-1,1/3\}$, $\{\infty,1/2\}$, $\{1\}$, respectively.
		Since $t^m=1-v^2$ and $m$ is odd, the map $v:C\to\PP^1$ has
		degree $m$ and is totally ramified over $-1,1,\infty$, with no
		other ramification. Thus $i_X(\nu,D)=3+2m$.
		The ramification points of $x(v)$ are $v=0,1$. The latter is marked.
		At each point over $v=0$, both $dt$ and $dx$ vanish simply and
		$x=-1/3$ is unmarked. The point over $t=\infty$ is marked.
		Thus $\deg R_D=m$ and
		\begin{equation}\label{eq:sharp}
			\deg_C\nu^*L=2m=(m-3)+(2m+3)-m
			=2g(C)-2+i_X(\nu,D)-\deg R_D .
		\end{equation}
		If $\deg R_D$ in \eqref{eq:normal} could be replaced by
		$\alpha\deg R_D$ with the same $\alpha$ for all $\eps>0$, even
		allowing an arbitrary error $O_\eps(d)$, division by $m$ and
		passage to the limit at fixed $\eps$ would give
		$2\le(1+\eps)(3-\alpha)$. Letting $\eps\downarrow0$ gives $\alpha\le1$.
		
		For arbitrary horizontal maps, even one fixed $\eps>0$ forces
		$\alpha\le1$. Take covers $\nu=(2,\tau)$ of a section, where
		$\deg\tau=2$ and $g(C)\to\infty$. Then $\deg_C\nu^*L=i_X(\nu,D)=0$
		and $\deg R_D=\deg\Ram(\tau)=2g(C)+2$. For $\alpha>1$ the proposed
		upper bound tends to $-\infty$.
	\end{example}
	\endgroup
	
	\section*{Funding}
	{\small
		\noindent Kefeng Liu is partially supported by the National Key Research and
		Development Program of China (grant 2024YFA1013201), the Natural Science
		Foundation of Chongqing (grant CSTB2024NSCQ-LZX0040), and the Special
		Project of Chongqing Municipal Science and Technology Bureau (grant
		2025CCZ015).\par
		\noindent Liangdi Zhang is supported by the National Natural Science
		Foundation of China (grant 12601080), the General Program of the
		Natural Science Foundation of Chongqing (grant CSTB2026NSCQ-GPX1340),
		the Scientific Research Foundation of Chongqing University of Technology
		(grant 2026ZDZ012), the Youth Project of the Science and Technology
		Research Program of Chongqing Education Commission of China (grant
		KJQN202601108), and the Chongqing Natural Science Foundation Innovation
		and Development Joint Fund (grant CSTB2025NSCQ-LZX0059).\par}

\end{document}